\documentclass[11pt,a4paper]{amsart}
\usepackage[utf8]{inputenc}
\usepackage[T1]{fontenc}
\usepackage{lmodern}
\usepackage{amssymb,amsmath,amsthm,booktabs}
\usepackage{euscript}
\usepackage{url}
\usepackage[hidelinks]{hyperref}
\usepackage[margin=2.7cm]{geometry}

\newtheorem{theorem}{Theorem}[section]
\newtheorem{lemma}[theorem]{Lemma}
\newtheorem{proposition}[theorem]{Proposition}
\newtheorem{corollary}[theorem]{Corollary}
\theoremstyle{definition}
\newtheorem{definition}[theorem]{Definition}
\newtheorem{remark}[theorem]{Remark}

\newcommand{\F}{\mathbb{F}}
\newcommand{\Z}{\mathbb{Z}}
\newcommand{\Sy}{\EuScript{S}}
\newcommand{\Sinf}{\Sy_{\infty}}
\newcommand{\Spi}{\Sy^{\pi}}
\newcommand{\Spu}{\Sy^{\pi}_{\mathrm{el}}}

\title{A family of ring classes between symmetric and reversible rings}
\author{José María Grau Ribas}
\address{Departamento de Matemáticas, Universidad de Oviedo, Spain}
\date{December 29, 2026}

\begin{document}

\begin{abstract}
For each $k\ge1$ we consider the class $\Sy_k$ of unital rings satisfying $a^kbc=0\Rightarrow a^kcb=0$ for all $a,b,c$: Lambek's symmetry restricted to first entries that are $k$-th powers. For $k=1$ this is symmetry, and every $\Sy_k$ is contained in the class of reversible rings. We determine the inclusions within the family completely: for $k,m\ge2$,
\[
\Sy_1\subsetneq\Sy_k\subsetneq\text{reversible},\qquad \Sy_k\subseteq\Sy_m\iff k\mid m,
\]
and if neither of $k,m$ divides the other, the two classes are incomparable. We also study versions in which the exponent depends on the element ($\Spu$) or on the triple ($\Spi$), and obtain, for every $k\ge2$, a strict chain
\[
\Sy_1\subsetneq\textstyle\bigcap_{j\ge2}\Sy_j\subsetneq\Sy_k\subsetneq\bigcup_j\Sy_j\subsetneq\Spu\subsetneq\Spi\subsetneq\text{reversible},
\]
whose last four terms coincide for finite rings. The main tools are a rotation lemma for truncated algebras and a theorem on cyclic monomial algebras: if the set of zero words is closed under rotation and under superwords, then $fg=0$ implies $uv=0$ for every word $u$ in the support of $f$ and $v$ in that of $g$; in particular the algebra is reversible. Finally, we show that the smallest order of a reversible ring outside $\Sy_k$ lies between $2^{\max(8,k+4)}$ and $2^{k^2+7k+9}$, with better upper bounds for $k=2,3$.
\end{abstract}

\maketitle

\section{Introduction}

A ring $R$ is \emph{reversible} if $ab=0$ implies $ba=0$ (Cohn~\cite{Cohn}) and \emph{symmetric} if $abc=0$ implies $acb=0$ (Lambek~\cite{Lambek}). For unital rings every symmetric ring is reversible: take $a=1$. The converse fails: Marks~\cite{Marks} proved that the group algebra $\F_2Q_8$ is reversible and not symmetric, and Szabo~\cite{Szabo} showed that $256$ is the smallest possible order of a reversible nonsymmetric ring; further examples are given in~\cite{Szabo2,Quat}, and Moore and Szabo~\cite{MS} determined, for each prime $p$, the smallest $e$ such that there is a reversible nonsymmetric ring of order $p^e$. Gutan and Kisielewicz~\cite{GK} characterized the reversible group algebras $K[G]$ of torsion groups over fields. Anderson and Camillo~\cite{AC} studied rings and semigroups whose zero products commute; for unital rings, reversible rings are their $ZC_2$ rings and symmetric rings are their $ZC_3$ rings. For a recent taxonomy of related classes see~\cite{Tax} and the references there.

In this paper we introduce the classes defined by symmetry restricted to first entries that are $k$-th powers,
\[
\Sy_k:\qquad a^kbc=0\ \Longrightarrow\ a^kcb=0,
\]
and determine their inclusions completely in terms of divisibility. The motivation is elementary: for unital rings, reversibility amounts to requiring symmetry only when the first entry is $1=1^k$. Requiring it when the first entry is a unit, an idempotent or a central element gives nothing new (Remark~\ref{obs:colapso}); requiring it when the first entry is a $k$-th power, on the other hand, does produce new classes.

In $\Sy_k$ the exponent is the same for all elements. We also consider three variants in which the quantification of the exponent changes: requiring it for all exponents at once,
\[
\Sinf=\textstyle\bigcap_{k\ge2}\Sy_k;
\]
letting it depend on the first entry,
\[
\Spu:\quad\text{for each }a\text{ there is }k\text{ with }a^kbc=0\Rightarrow a^kcb=0\text{ for all }b,c;
\]
and letting it depend on the triple,
\[
\Spi:\quad\text{if }abc=0,\text{ there is }n\text{ with }a^ncb=0.
\]
All of them lie between symmetric and reversible rings.

The main results are:
\begin{itemize}
\item the divisibility theorem (Theorem~\ref{thm:main}): for $k,m\ge2$, $\Sy_k\subseteq\Sy_m$ if and only if $k\mid m$, and $\Sy_1\subsetneq\Sy_k\subsetneq$ reversible;
\item a theorem on cyclic monomial algebras (Theorem~\ref{thm:monociclica}), which rules out cancellations in zero products and yields reversibility without truncation;
\item the strict chain (Theorem~\ref{thm:cadena})
\[
\Sy_1\subsetneq\Sinf\subsetneq\Sy_k\subsetneq\textstyle\bigcup_j\Sy_j\subsetneq\Spu\subsetneq\Spi\subsetneq\text{reversible},
\]
whose last four terms coincide for finite rings;
\item bounds for the smallest order of a reversible ring outside $\Sy_k$ (Section~\ref{sec:cotas}).
\end{itemize}

Section~\ref{sec:prelim} collects preliminaries; Section~\ref{sec:familia} defines the family; Section~\ref{sec:rot} gives the rotation lemma; Section~\ref{sec:B} constructs a reversible ring of dimension $17$ outside $\Sy_2$; Section~\ref{sec:todas} studies rings lying in every $\Sy_k$; Section~\ref{sec:div} proves the divisibility theorem; Section~\ref{sec:mono} deals with cyclic monomial algebras; Section~\ref{sec:nounif} with the nonuniform versions; Section~\ref{sec:cotas} with size bounds; and Section~\ref{sec:prob} collects open problems. Appendix~\ref{ap:comp} describes the computer verifications.

\section{Preliminaries}\label{sec:prelim}

All rings are associative and unital. $J(R)$ denotes the Jacobson radical of $R$. If $R$ is local and finite, $J=J(R)$ is its unique maximal ideal, coincides with the set of noninvertible elements and is nilpotent.

The following facts are well known; we include short proofs for completeness.

\begin{lemma}\label{lem:rev}
Let $R$ be reversible.
\begin{enumerate}
\item (Insertion of factors, IFP) If $u_1u_2\cdots u_n=0$, then $u_1r_1u_2r_2\cdots r_{n-1}u_n=0$ for all $r_i\in R$.
\item (Rotation) If $u_1\cdots u_n=0$, every cyclic rotation $u_i\cdots u_nu_1\cdots u_{i-1}$ is zero.
\item $R$ is abelian: every idempotent is central.
\end{enumerate}
\end{lemma}

\begin{proof}
(1) From $ab=0$ we get $ba=0$, hence $bar=0$ and $arb=0$; the general case follows by induction. (2) Apply reversibility to $(u_1\cdots u_{i-1})(u_i\cdots u_n)=0$. (3) We have $(er-ere)e=0$, and by reversibility $e(er-ere)=0$, that is, $er=ere$; similarly, $e(re-ere)=0$ gives $(re-ere)e=0$, that is, $re=ere$.
\end{proof}

\section{The family \texorpdfstring{$\Sy_k$}{S\_k}}\label{sec:familia}

\begin{definition}
Let $k\ge1$. A ring $R$ is \emph{$k$-symmetric}, written $R\in\Sy_k$, if
\[
a^kbc=0\;\Longrightarrow\;a^kcb=0\qquad\text{for all }a,b,c\in R.
\]
That is, $R$ satisfies the symmetry condition whenever the first entry is a $k$-th power. In particular, $\Sy_1$ is the class of symmetric rings.
\end{definition}

\begin{proposition}\label{prop:basica}
For every $k\ge1$:
\begin{enumerate}
\item $\Sy_1\subseteq\Sy_k\subseteq$ reversible;
\item if $k\mid m$, then $\Sy_k\subseteq\Sy_m$;
\item $\Sy_k$ is closed under subrings with the same identity and under arbitrary direct products.
\end{enumerate}
\end{proposition}

\begin{proof}
(1) The first inclusion is immediate. For the second, take $a=1$: if $bc=0$, then $1^kbc=0$, hence $cb=1^kcb=0$. (2) If $m=kr$, then $a^m=(a^r)^k$, so the condition defining $\Sy_m$ is a special case of the one defining $\Sy_k$. (3) The condition is a quasi-identity, $\forall a,b,c\ (a^kbc=0\to a^kcb=0)$, and in a product it is checked componentwise.
\end{proof}

Since $\Sy_k$ is defined by a quasi-identity, it is a quasivariety of unital rings. Conversely, if $\prod_iR_i\in\Sy_k$, each factor $R_j$ lies in $\Sy_k$: a witness of failure in $R_j$, extended by zeros to the other components, is a witness of failure in the product. We shall use without further mention that a product lies in $\Sy_k$ if and only if each factor does.

\begin{proposition}[Independence of position]\label{prop:posicion}
Let $R$ be reversible and let $T\subseteq R$ be any subset. The following are equivalent:
\begin{enumerate}
\item $abc=0\Rightarrow acb=0$ whenever $a\in T$;
\item $abc=0\Rightarrow acb=0$ whenever one of $a,b,c$ lies in $T$.
\end{enumerate}
In particular, in $\Sy_k$ it does not matter in which factor the $k$-th power occurs.
\end{proposition}

\begin{proof}
It suffices to show (1)$\Rightarrow$(2). By Lemma~\ref{lem:rev}(2), zero products are preserved under rotation. If $b\in T$: from $abc=0$, rotating, $bca=0$; by (1) with $b$ in front, $bac=0$; rotating, $acb=0$. If $c\in T$: rotating, $cab=0$; by (1), $cba=0$; rotating, $acb=0$.
\end{proof}

\begin{remark}\label{obs:colapso}
Requiring symmetry for the following kinds of first entries gives nothing beyond reversibility. If $R$ is reversible and $abc=0$, then $acb=0$ in each of the following cases:
\begin{itemize}
\item $a$ a unit: $abc=0$ is equivalent to $bc=0$, and $acb=0$ to $cb=0$;
\item $a$ central: from $a(bc)=0$ we get $(bc)a=0$, hence $b(ca)=0$ and $(ca)b=0$, so $acb=cab=0$;
\item $a$ idempotent: $a$ is central by Lemma~\ref{lem:rev}(3).
\end{itemize}
Hence, for unital rings, the classes defined by requiring $a$ to be a unit, an idempotent or central coincide with the class of reversible rings. Powers, on the other hand, give new classes.
\end{remark}

\begin{lemma}\label{lem:central}
If $R$ is reversible and every $k$-th power in $R$ is central or a unit, then $R\in\Sy_k$.
\end{lemma}

\begin{proof}
Let $a^kbc=0$. Apply Remark~\ref{obs:colapso} to the triple $(a^k,b,c)$: since $a^k$ is a unit or central, $a^kcb=0$.
\end{proof}

\begin{lemma}\label{lem:nilp}
Let $R$ be a local reversible ring whose maximal ideal $J$ satisfies $J^{m+2}=0$. Then $R\in\Sy_m$.
\end{lemma}

\begin{proof}
Let $a,b,c\in R$ with $a^mbc=0$. If one of $a,b,c$ is a unit, then $a^mcb=0$ by Remark~\ref{obs:colapso} and Proposition~\ref{prop:posicion} with $T$ the set of units. If none is, $a^mcb\in J^{m+2}=0$.
\end{proof}

\section{A rotation lemma}\label{sec:rot}

Let $K$ be a field, $X$ a finite alphabet and $F=K\langle X\rangle=\bigoplus_d F_d$ the free algebra, graded by length. On $F_n$ let $\rho$ be the cyclic rotation, defined on words by $\rho(x_1x_2\cdots x_n)=x_2\cdots x_nx_1$ and extended linearly.

\begin{lemma}\label{lem:rot}
Let $n\ge2$ and let $W\subseteq F_n$ be a subspace with $\rho(W)=W$. Then
\[
A=K\langle X\rangle\Big/\Big(W\oplus\bigoplus_{d>n}F_d\Big)
\]
is reversible.
\end{lemma}

\begin{proof}
$I=W\oplus\bigoplus_{d>n}F_d$ is a graded two-sided ideal, since multiplying $W$ by anything of degree $\ge1$ lands in degree $>n$. Thus $A$ is graded, with $A_d=F_d$ for $d<n$, $A_n=F_n/W$ and $A_d=0$ for $d>n$.

Let $u,v\in A$ with $uv=0$. If $u$ has nonzero constant term, it is a unit (its positive-degree part is nilpotent) and $v=0$; likewise if $v$ does. So assume $u,v$ have no constant term, and let $u_i$, $v_j$ be their homogeneous components of lowest degree.
\begin{itemize}
\item If $i+j<n$: the degree-$(i+j)$ component of $uv$ is $u_iv_j$ computed in $F$, which is nonzero since $F$ has no zero divisors; as there are no relations in degree $<n$, $uv\neq0$, a contradiction.
\item If $i+j>n$: then $vu$ also has degree $>n$, so $vu=0$.
\item If $i+j=n$: $uv=u_iv_j+W$ and $vu=v_ju_i+W$. For words $p$ of length $i$ and $q$ of length $j$ we have $qp=\rho^{i}(pq)$; by bilinearity, $v_ju_i=\rho^{i}(u_iv_j)$. Since $W$ is $\rho$-invariant, $u_iv_j\in W$ implies $v_ju_i\in W$, that is, $vu=0$.\qedhere
\end{itemize}
\end{proof}

\begin{remark}\label{obs:mecanismos}
$W$ need not be spanned by words: it suffices for it to be invariant under the cyclic group $\langle\rho\rangle$. This allows one to build reversible rings with prescribed zero products in a given degree. The mechanism of the proof is that, since there are relations only in the top degree, the degrees of the lowest-degree components of the factors determine a single cut $i+j=n$; in Theorem~\ref{thm:monociclica} it will be the monomial structure that prevents cancellations between different cuts, and Remark~\ref{obs:nomono} shows what goes wrong when neither of these two conditions holds.
\end{remark}

\section{Reversible rings outside \texorpdfstring{$\Sy_k$}{S\_k}: the rings \texorpdfstring{$B$}{B} and \texorpdfstring{$B_k$}{B\_k}}\label{sec:B}

This section gives an example with two generators and dimension 17. Let $X=\{x,y\}$ and $n=4$. We consider two of the orbits of $\rho$ on words of length $4$, indexed so that $\rho$ sends position $i$ to $i+1$ (mod~4):
\begin{center}
\begin{tabular}{lcccc}
\toprule
$i$ & $0$ & $1$ & $2$ & $3$\\
\midrule
$O_1$ & $xxxy$ & $xxyx$ & $xyxx$ & $yxxx$\\
$O_2$ & $xxyy$ & $xyyx$ & $yyxx$ & $yxxy$\\
\bottomrule
\end{tabular}
\end{center}
Define the linear map $\varphi\colon F_4\to Kp\oplus Kp'$: the word in position $i$ of $O_1$ goes to $p'$ if $i$ is even and to $p$ if $i$ is odd; the word in position $i$ of $O_2$ goes to $p$ if $i$ is even and to $p'$ if $i$ is odd; every other word goes to $0$. Let $W=\ker\varphi$.

\begin{lemma}\label{lem:inv}
$\rho(W)=W$.
\end{lemma}

\begin{proof}
Rotation changes the parity of the position, so $\varphi\circ\rho=\sigma\circ\varphi$, where $\sigma$ swaps $p$ and $p'$. Since $\sigma$ is invertible, $\ker(\varphi\circ\rho)=\ker\varphi$, that is, $\rho^{-1}(W)=W$.
\end{proof}

\begin{theorem}\label{thm:B}
Let $B=K\langle x,y\rangle/\big(W\oplus\bigoplus_{d>4}F_d\big)$. Then:
\begin{enumerate}
\item $\dim_K B=17$; over $K=\F_2$, $|B|=2^{17}=131\,072$;
\item $B$ is reversible;
\item $B$ is not in $\Sy_2$.
\end{enumerate}
\end{theorem}

\begin{proof}
(1) There are $1+2+4+8=15$ words of length $\le3$, and the degree-$4$ component $F_4/W\cong K^2$ of $B$ has basis $\{p,p'\}$. (2) Lemmas~\ref{lem:rot} and~\ref{lem:inv}. (3) Take $a=x$, $b=y$, $c=x-y$:
\[
x^2y(x-y)=xxyx-xxyy=p-p=0,\qquad x^2(x-y)y=xxxy-xxyy=p'-p\neq0.\qedhere
\]
\end{proof}

Explicitly, $B$ is the quotient of $K\langle x,y\rangle$ by the words of length $\ge5$, the words of length $4$ outside $O_1\cup O_2$, and the identifications
\[
xxyx=yxxx=xxyy=yyxx\;(=p),\qquad xyxx=xxxy=xyyx=yxxy\;(=p').
\]

\begin{remark}[Computer check, $K=\F_2$]\label{obs:Bcomp}
The claims of Theorem~\ref{thm:B} have also been checked by computer (Appendix~\ref{ap:comp}): the implementation of the multiplication table is associative (a check of the code, since $B$ is a quotient of an associative algebra), the witness in (3) gives exactly $p'-p$, and for each of the $2^{16}$ elements $u\in J(B)$ the kernel of $v\mapsto uv$ is contained in that of $v\mapsto vu$.
\end{remark}

\begin{remark}[A monomial example]\label{obs:monoS2}
There is also a purely combinatorial reason why reversibility does not imply $\Sy_2$. Let $Z$ be the set of words in $b,c,d$ whose cyclic word contains the letters $d,d,b,c$ at four distinct positions, in this cyclic order, possibly with other letters in between. $Z$ is closed under rotation, since the condition depends only on the cyclic word, and under superwords, since inserting letters preserves the cyclic order of the chosen positions. By Corollary~\ref{cor:monorev} (proved in Section~\ref{sec:mono} independently of this section), $A=K\langle b,c,d\rangle/(Z)$ is reversible. Moreover $d^2bc\in Z$, while $d^2cb\notin Z$: the cyclic word $ddcb$ is a rotation of the reverse of $ddbc$ and does not contain $d,d,b,c$ in this cyclic order. Hence $d^2bc=0\neq d^2cb$ and $A\notin\Sy_2$. Adding to $Z$ all words of length $\ge5$ preserves both closure properties and gives a finite example of dimension $121-4=117$. In $A$, reversibility has a combinatorial origin (the consequences of reversibility in Lemma~\ref{lem:rev} preserve the cyclic order of the factors), whereas in $B$, which is much smaller, it comes from linear invariance under $\rho$ (Lemma~\ref{lem:rot}).
\end{remark}

\subsection*{An infinite family}
The ring $B$ is the first member of a family indexed by $k\ge1$ that separates reversibility from each $\Sy_k$.

\begin{definition}[The rings $B_k$]\label{def:Bk}
Let $X=\{x,y\}$, $n=k+2$, $e_i=\rho^i(x^{k+1}y)$ and $f_i=\rho^i(x^ky^2)$ for $0\le i<n$, which form two disjoint orbits of size $n$. Let $g\in K[t]$ be a divisor of $t^n-1$ that does not divide $1-t$ (for instance $g=t^n-1$, which has degree $n>1$), and let $Q=K[t]/(g)$. Define $\varphi\colon F_n\to Q$ by $e_i\mapsto t^i$, $f_i\mapsto t^{i+1}$ and every other word $\mapsto0$, and
\[
B_k=K\langle x,y\rangle\Big/\Big(\ker\varphi+\text{span of the words of length}>k+2\Big).
\]
\end{definition}

\begin{theorem}\label{thm:Bk}
$B_k$ is reversible, is not in $\Sy_k$, and $\dim_K B_k=2^{k+2}-1+\deg g$.
\end{theorem}

\begin{proof}
Since $g\mid t^n-1$, we have $t^n=1$ in $Q$, so $\varphi\circ\rho=t\cdot\varphi$ also at the steps $e_{n-1}\mapsto e_0$ and $f_{n-1}\mapsto f_0$. Hence $\rho(\ker\varphi)\subseteq\ker\varphi$, with equality because $\rho$ is bijective on $F_n$, and $B_k$ is reversible by Lemma~\ref{lem:rot}. With $a=x$, $b=y$, $c=x-y$: $a^kbc=e_1-f_0\mapsto t-t=0$, and $a^kcb=e_0-f_0\mapsto1-t\neq0$. Finally, $\varphi$ is surjective, since the elements $\varphi(e_i)=t^i$ span $Q$; hence $\dim F_n/\ker\varphi=\dim Q=\deg g$, and there are $2^{k+2}-1$ words of length $<n$.
\end{proof}

For $k=2$ and $g=t^2-1$ (which is $(t+1)^2$ over $\F_2$) we recover $B$, over any field $K$: here $e_i$ and $f_i$ are the words in position $i$ of $O_1$ and $O_2$ in the table at the beginning of this section, and since $t^2=1$ in $Q$, the words $e_1,e_3,f_0,f_2$ map to $t$ and $e_0,e_2,f_1,f_3$ map to $1$; with $t\leftrightarrow p$ and $1\leftrightarrow p'$, this is the identification above. Moreover $B_k$ is graded and local with $J^{k+3}=0$, so $B_k\in\Sy_m$ for every $m\ge k+1$ by Lemma~\ref{lem:nilp}.

\section{Reversible nonsymmetric rings lying in every \texorpdfstring{$\Sy_k$}{S\_k}}\label{sec:todas}

\begin{proposition}\label{prop:Q8}
$\F_2Q_8$ lies in $\Sy_k$ for every $k\ge2$ and is not symmetric.
\end{proposition}

\begin{proof}
$\F_2Q_8$ is reversible and not symmetric by~\cite{Marks}.

\emph{Squares.} Let $\zeta$ be the central element of order $2$ in $Q_8$. Two elements $g,h\in Q_8$ either commute or satisfy $hg=\zeta gh$, and $g^2\in\{1,\zeta\}$. For $\alpha=\sum a_g g$ with $a_g\in\F_2$ (so $a_g^2=a_g$),
\[
\alpha^2=\sum_g a_g\,g^2+(1+\zeta)\sum_{\{g,h\}\ \text{noncommuting}}a_ga_h\,gh.
\]
Here $(1+\zeta)gh=(1+\zeta)hg$ for noncommuting $g,h$, so the second sum does not depend on the order within each pair. The first summand lies in $\F_2\cdot1+\F_2\cdot\zeta$, which is central. Every commutator $gh-hg$ of group elements is $0$ or $(1+\zeta)gh$, so by bilinearity every commutator $[\beta,\gamma]$ lies in $(1+\zeta)\F_2Q_8$. Since $(1+\zeta)^2=1+\zeta^2=0$ and $1+\zeta$ is central, $[(1+\zeta)\beta,\gamma]=(1+\zeta)[\beta,\gamma]=0$; so the ideal $(1+\zeta)\F_2Q_8$ commutes with everything and the second summand is also central. Hence every square is central.

\emph{$k=2$.} Every square is central, and Lemma~\ref{lem:central} applies.

\emph{$k\ge3$.} Since $Q_8$ is a $2$-group, $\F_2Q_8$ is local, and its radical $J$ (the augmentation ideal) satisfies $J^5=0$: by Jennings' theorem~\cite{Jennings} the Loewy series has layers of dimensions $1,2,2,2,1$, so $|J|=128$, $|J^2|=32$, $|J^3|=8$, $|J^4|=2$. By Lemma~\ref{lem:nilp}, $\F_2Q_8\in\Sy_k$ for every $k\ge3$.
\end{proof}

\begin{proposition}\label{prop:HZ4}
$\mathbb{H}(\Z_4)=\Z_4\langle i,j\rangle/(i^2+1,\,j^2+1,\,ij+ji)$ is reversible, not symmetric, and lies in $\Sy_k$ for every $k\ge2$; that is, $\mathbb{H}(\Z_4)\in\Sinf$ (Definition~\ref{def:nounif}).
\end{proposition}

\begin{proof}
Every commutator in $\mathbb{H}(\Z_4)$ lies in $2\mathbb{H}(\Z_4)$, since $ij-ji=2ij$ and similarly for the other pairs. Write $q=\alpha+v$ with $\alpha\in\Z_4$ and $v$ the pure part. Then $q^2=\alpha^2-\nu(v)+2\alpha v$, where $\nu(v)$ is the sum of the squares of the coordinates of $v$. The first summand is scalar, and the second is central because $[2\alpha v,r]=2\alpha[v,r]\in4\mathbb{H}(\Z_4)=0$. Thus every square is central, and since $\mathbb{H}(\Z_4)$ is reversible and not symmetric~\cite[Remark~5]{GMOz}, Lemma~\ref{lem:central} gives $\mathbb{H}(\Z_4)\in\Sy_2$. For $k\ge3$: $\mathbb{H}(\Z_4)$ is local, with maximal ideal $J=\mathbb{H}(\Z_4)(1+i)+\mathbb{H}(\Z_4)(1+j)$ (note that $(1+i)^2=2i$, so $2\in J$, and the quotient is $\F_2$); $J$ consists of the elements whose four coordinates have even sum. The quotient $\mathbb{H}(\Z_4)/2\mathbb{H}(\Z_4)$ is the group algebra $\F_2[C_2\times C_2]$, whose augmentation ideal has square spanned by the image of $(1+i)(1+j)$; together with $2=(1+i)(1-i)\in J^2$ this gives $J^2=2\mathbb{H}(\Z_4)+\Z_4(1+i+j+ij)$, and similarly $J^3=2J$, $J^4=\{0,2(1+i+j+ij)\}$ and $J^5=0$; thus $|J|=128$, $|J^2|=32$, $|J^3|=8$, $|J^4|=2$, and Lemma~\ref{lem:nilp} gives $\mathbb{H}(\Z_4)\in\Sy_k$ for $k\ge3$.
\end{proof}

A third example, of order $2^9$, is the ring $B_1$ of Definition~\ref{def:Bk} over $\F_2$ with $g=t^2+t+1$: it is reversible and not symmetric by Theorem~\ref{thm:Bk}, and since $J^4=0$ it lies in every $\Sy_m$ with $m\ge2$ by Lemma~\ref{lem:nilp}.

Appendix~\ref{ap:comp} lists checks of membership in $\Sy_2$ for further reversible nonsymmetric rings, some of them with squares that are neither central nor units.

\section{Divisibility and the main theorem}\label{sec:div}

Let $X=\{x,y,z\}$. For a word $w$ of length $m+2$ with $m$ letters $x$, one $y$ and one $z$, read cyclically, let $\delta(w)$ be the number of letters $x$ between the $y$ and the next $z$, moving forward. This number does not change under rotation of $w$; for instance, $\delta(x^myz)=0$ and $\delta(x^mzy)=m$. Define
\[
\Sigma_{k,m}=\{w:\ |w|=m+2,\ |w|_x=m,\ |w|_y=|w|_z=1,\ \delta(w)\equiv0\pmod k\},\qquad C_{k,m}=K\langle x,y,z\rangle\Big/\Big(K\Sigma_{k,m}+\textstyle\bigoplus_{d>m+2}F_d\Big).
\]

\begin{lemma}\label{lem:p}
Let $u,v$ be words. If $x^suv\in \Sigma_{k,m}$ with $k\mid s$, then $x^svu\in \Sigma_{k,m}$.
\end{lemma}

\begin{proof}
We compare $\delta$ in both words according to where $y$ and $z$ lie; let $r_1$ and $r_2$ be the numbers of $x$'s in the segments of $u$ and $v$ traversed from $y$ to $z$.
\begin{center}
\begin{tabular}{lcc}
\toprule
Position of $y,z$ & $\delta(x^suv)$ & $\delta(x^svu)$\\
\midrule
both in $u$, or both in $v$ & \multicolumn{2}{c}{equal}\\
$y$ in $u$, $z$ in $v$ & $r_1+r_2$ & $r_1+s+r_2$\\
$y$ in $v$, $z$ in $u$ & $r_1+s+r_2$ & $r_1+r_2$\\
\bottomrule
\end{tabular}
\end{center}
Since $k\mid s$, the class of $\delta$ modulo $k$ does not change.
\end{proof}

\begin{theorem}\label{thm:Ckm}
Let $k\ge2$ and $m\ge1$.
\begin{enumerate}
\item $C_{k,m}$ is reversible.
\item $C_{k,m}$ lies in $\Sy_k$.
\item If $k\nmid m$, $C_{k,m}$ is not in $\Sy_m$.
\end{enumerate}
\end{theorem}

\begin{proof}
(1) $\Sigma_{k,m}$ is closed under rotation and its words have length $m+2$; apply Lemma~\ref{lem:rot} with $n=m+2$ and $W$ spanned by $\Sigma_{k,m}$.

(3) $x^m\cdot y\cdot z$ has $\delta=0$, so it is zero; $x^m\cdot z\cdot y$ has $\delta=m\not\equiv0\pmod k$, so it is not zero.

(2) Let $a,b,c\in C_{k,m}$ with $a^kbc=0$; we want $a^kcb=0$. If one of $a,b,c$ is a unit, the conclusion follows from reversibility (Remark~\ref{obs:colapso} and Proposition~\ref{prop:posicion} with $T$ the set of units). Assume none is, that is, they have no constant term; we may also assume $a,b,c\neq0$, since otherwise both products vanish. Let $a_e$, $b_j$, $c_l$ be their nonzero homogeneous components of lowest degree, of degrees $e,j,l\ge1$. We argue in several steps.
\begin{enumerate}
\item[(i)] \emph{Below degree $m+2$ there are no relations.} If $ek+j+l<m+2$, the degree-$(ek+j+l)$ component of $a^kbc$ is $a_e^kb_jc_l$ computed in the free algebra, which has no zero divisors; thus $a^kbc\ne0$, contrary to the hypothesis.
\item[(ii)] \emph{Above it, everything vanishes.} If $ek+j+l>m+2$, all components of $a^kcb$ have degree $>m+2$, so $a^kcb=0$.
\item[(iii)] \emph{In degree $m+2$ the relations are monomial.} If $ek+j+l=m+2$, then $a^kbc=a_e^kb_jc_l$ and $a^kcb=a_e^kc_lb_j$ in $C_{k,m}$, and a homogeneous element of degree $m+2$ is zero if and only if every word in its support lies in $\Sigma_{k,m}$.
\item[(iv)] \emph{There are no cancellations.} Once the block lengths $e,\dots,e,j,l$ are fixed, each word of length $m+2$ has exactly one decomposition $w=d_1\cdots d_kb'c'$ with $|d_i|=e$, $|b'|=j$, $|c'|=l$. Hence the coefficient of $d_1\cdots d_kb'c'$ in $a_e^kb_jc_l$ is the product of the coefficients of $d_1,\dots,d_k$ in $a_e$, of $b'$ in $b_j$ and of $c'$ in $c_l$, which is nonzero. Thus $a_e^kb_jc_l=0$ is equivalent to $d_1\cdots d_kb'c'\in \Sigma_{k,m}$ for all words $d_i$ in the support of $a_e$, $b'$ in that of $b_j$ and $c'$ in that of $c_l$.
\item[(v)] \emph{The base of the power is a power of $x$.} If a word $d$ in the support of $a_e$ contained $y$ or $z$, the word $d^k$ would contain at least $k\ge2$ occurrences of $y$ or at least $k\ge2$ occurrences of $z$, whereas every word of $\Sigma_{k,m}$ contains exactly one $y$ and one $z$; this would contradict (iv). Hence $a_e=\alpha x^e$ with $\alpha\in K^\times$.
\item[(vi)] \emph{Conclusion.} With $s=ek$, by (iv) and (v) we have $x^sb'c'\in \Sigma_{k,m}$ for all words $b'$ of $b_j$ and $c'$ of $c_l$. By Lemma~\ref{lem:p}, since $k\mid s$, also $x^sc'b'\in \Sigma_{k,m}$, and by (iii) $a^kcb=0$.\qedhere
\end{enumerate}
\end{proof}

\begin{theorem}[Main theorem]\label{thm:main}
For $k,m\ge2$,
\[
\text{symmetric}\subsetneq\Sy_k\subsetneq\text{reversible},\qquad \Sy_k\subseteq\Sy_m\iff k\mid m,
\]
and the inclusion is strict when $k\mid m$, $k\neq m$. If neither of $k,m$ divides the other, the classes $\Sy_k$ and $\Sy_m$ are incomparable.
\end{theorem}

\begin{proof}
If $k\mid m$, then $\Sy_k\subseteq\Sy_m$ by Proposition~\ref{prop:basica}(2). If moreover $k\neq m$, then $m\ge2k\ge k+1$, so $B_k$ lies in $\Sy_m$ but not in $\Sy_k$ (Theorem~\ref{thm:Bk} and the paragraph after it), and the inclusion is strict. If $k\nmid m$, $C_{k,m}$ lies in $\Sy_k$ and not in $\Sy_m$, hence $\Sy_k\not\subseteq\Sy_m$. For the upper bound, $C_{k+1,k}$ is reversible and not in $\Sy_k$. For the lower one, $\F_2Q_8$ lies in $\Sy_k$ and is not symmetric (Proposition~\ref{prop:Q8}).
\end{proof}

\begin{remark}[Consequences]
The classes $\Sy_p$, $p$ prime, form an infinite antichain; $\Sy_2\subsetneq\Sy_4\subsetneq\Sy_8\subsetneq\cdots$ is an infinite chain, and so is any divisibility chain. The product $\prod_{k\ge2} C_{k+1,k}$ is reversible and lies in no $\Sy_k$ with $k\ge2$, so the union of the family does not reach the reversible rings. For example, $C_{2,3}$, whose set $\Sigma_{2,3}$ consists of the rotations of $xxxyz$ and $xxzxy$, separates $\Sy_2$ from $\Sy_3$.
\end{remark}

\begin{proposition}[Intersections]\label{prop:inter}
Let $k,m\ge2$ be such that neither divides the other, and let $d=\gcd(k,m)$. Then $\Sy_d\subsetneq\Sy_k\cap\Sy_m$.
\end{proposition}

\begin{proof}
The inclusion is Proposition~\ref{prop:basica}(2). Since $k,m\ge d+1$, the ring $B_d$ lies in $\Sy_k$ and in $\Sy_m$ (it is local with $J^{d+3}=0$; see the paragraph after Theorem~\ref{thm:Bk} and Lemma~\ref{lem:nilp}), and not in $\Sy_d$ (Theorem~\ref{thm:Bk}). If $d=1$, $\F_2Q_8$ also works, as it lies in every $\Sy_j$ with $j\ge2$ (Proposition~\ref{prop:Q8}).
\end{proof}

\section{Cyclic monomial algebras}\label{sec:mono}

Lemma~\ref{lem:rot} requires the algebra to be free below the degree of the relations. For monomial relations this restriction disappears.

\begin{theorem}[Cyclic monomial algebras]\label{thm:monociclica}
Let $K$ be a field and $Z$ a set of nonempty words over an alphabet $X$, closed under superwords ($w\in Z\Rightarrow pwq\in Z$) and under rotation ($uv\in Z\Rightarrow vu\in Z$). Let $A=K\langle X\rangle/(Z)$. If $fg=0$ in $A$, then $uv\in Z$ for every word $u$ in the support of $f$ and $v$ in the support of $g$, supports being taken with respect to the basis of $A$ formed by the words not in $Z$.
\end{theorem}

\begin{proof}
Since $Z$ is closed under superwords, the ideal $(Z)$ is the subspace spanned by $Z$, so the words not in $Z$ form a basis of $A$. Suppose $fg=0$ and let
\[
P=\{(u,v):u\in\operatorname{supp}f,\ v\in\operatorname{supp}g,\ uv\notin Z\}.
\]
If $P\neq\emptyset$, choose $(u,v)\in P$ with $|uv|$ minimal and let $w=uv$. The coefficient of $w$ in $fg$ is the sum of $f_{u'}g_{v'}$ over the pairs $(u',v')\in\operatorname{supp}f\times\operatorname{supp}g$ with $u'v'=w$; we show that $(u,v)$ is the only one. If $|u'|<|u|$, then $u=u's$ and $v'=sv$ with $s$ nonempty. If $u'v\in Z$, then by rotation $vu'\in Z$, by the superword property $vu's\in Z$, and by rotation $u'sv=w\in Z$, which is false; so $(u',v)\in P$ with $|u'v|<|uv|$, contradicting minimality. If $|u'|>|u|$, then $u'=us$ and $v=sv'$, and in the same way $uv'\in Z$ would give $v'us\in Z$ and $w\in Z$; so $(u,v')\in P$ is shorter. Therefore the coefficient of $w\notin Z$ in $fg$ is $f_ug_v\neq0$, a contradiction. Hence $P=\emptyset$.
\end{proof}

\begin{corollary}\label{cor:monorev}
Under the hypotheses of Theorem~\ref{thm:monociclica}, $A$ is reversible.
\end{corollary}

\begin{proof}
If $fg=0$, by the theorem $uv\in Z$ for all pairs of words in the supports; by rotation $vu\in Z$, hence $gf=0$.
\end{proof}

Cyclic closure prevents cancellation: two different factorizations of the same nonzero word produce another, shorter pair from the supports whose product is nonzero. The corollary contains the monomial case of Lemma~\ref{lem:rot}, with no need to truncate at a given degree.

\begin{remark}[The nonmonomial case]\label{obs:nomono}
Corollary~\ref{cor:monorev} does not extend to arbitrary homogeneous ideals with each component invariant under rotation. Let $A=\F_2\langle x,y\rangle/I$, where $I$ contains all words of length $\ge5$ and:
\begin{itemize}
\item in degree $3$, the words with at least two $y$'s: $yyx$, $yxy$, $xyy$, $yyy$;
\item in degree $4$, all words except two classes: $xxxy=xyxx$ (call it $p'$) and $xxyx=yxxx$ (call it $p$).
\end{itemize}
Each $I_d$ is invariant under rotation, since $\rho$ maps $xxxy\mapsto xxyx\mapsto xyxx\mapsto yxxx\mapsto xxxy$, and $\dim A=13$. With $u=y+x^2$ and $v=yx+x^3$,
\begin{align*}
uv&=yyx+yxxx+xxyx+x^5=0+p+p+0=0,\\
vu&=yxy+yxxx+xxxy+x^5=0+p+p'+0\neq0.
\end{align*}
So $A$ is not reversible. The failure comes from mixing degrees: two different cuts, $(1,3)$ and $(2,2)$, contribute to the top degree, and each rotates by a different amount. The hypothesis that there are relations only in the top degree (Lemma~\ref{lem:rot}) or that they are monomial (Theorem~\ref{thm:monociclica}) rules out exactly this.
\end{remark}

\section{Variants with other quantifications of the exponent: \texorpdfstring{$\Sinf$, $\Spu$ and $\Spi$}{S-infinity, S-pi}}\label{sec:nounif}

In $\Sy_k$ the exponent $k$ is the same for all elements. We now study what happens if it is required for all exponents at once, or allowed to depend on the element or on the triple.

\begin{definition}\label{def:nounif}
Let $R$ be a unital ring.
\begin{enumerate}
\item $R$ is \emph{power-symmetric}, $R\in\Sinf$, if $R\in\Sy_k$ for every $k\ge2$; that is, $\Sinf=\bigcap_{k\ge2}\Sy_k$.
\item $R$ is \emph{elementwise $\pi$-symmetric}, $R\in\Spu$, if for each $a\in R$ there is $k=k(a)\ge1$ such that $a^kbc=0\Rightarrow a^kcb=0$ for all $b,c\in R$.
\item $R$ is \emph{$\pi$-symmetric}, $R\in\Spi$, if for all $a,b,c$ with $abc=0$ there is $n=n(a,b,c)\ge1$ with $a^ncb=0$.
\end{enumerate}
\end{definition}

\begin{proposition}\label{prop:cadenaNU}
For every $k\ge2$,
\[
\Sy_1\subseteq\Sinf\subseteq\Sy_k\subseteq\textstyle\bigcup_j\Sy_j\subseteq\Spu\subseteq\Spi\subseteq\text{reversible}.
\]
Moreover $\Sinf=\bigcap_{p\ \text{prime}}\Sy_p$.
\end{proposition}

\begin{proof}
The first three inclusions follow from the definitions and Proposition~\ref{prop:basica}(1). If $R\in\Sy_j$, take $k(a)=j$ for all $a$. If $R\in\Spu$ and $abc=0$, with $k=k(a)$ we have $a^kbc=a^{k-1}(abc)=0$, hence $a^kcb=0$. If $R\in\Spi$ and $bc=0$, taking $a=1$ gives $cb=1^ncb=0$. Finally, every $k\ge2$ is a multiple of some prime $p$, and $\Sy_p\subseteq\Sy_k$ by Proposition~\ref{prop:basica}.
\end{proof}

\begin{proposition}[Finite case]\label{prop:finitoNU}
If $R$ is finite and reversible, there is $N\ge1$ with $R\in\Sy_N$. Consequently, for finite rings,
\[
\text{reversible}=\Spi=\Spu=\textstyle\bigcup_k\Sy_k.
\]
\end{proposition}

\begin{proof}
By Lemma~\ref{lem:rev} idempotents are central, so $R=R_1\times\cdots\times R_r$ with each $R_i$ finite, reversible and without nontrivial idempotents; a finite ring without nontrivial idempotents is local, so each $R_i$ is local with nilpotent radical $J_i$. Let $N$ be such that $J_i^N=0$ for all $i$. If $a\in J_i$, then $a^N=0$. Otherwise $a$ is a unit: $a^Nbc=0$ implies $bc=0$, hence $cb=0$ and $a^Ncb=0$. Thus each $R_i$, and hence $R$, lies in $\Sy_N$. The rest follows from Proposition~\ref{prop:cadenaNU}.
\end{proof}

\begin{theorem}\label{thm:unionA}
$\bigcup_k\Sy_k\subsetneq\Spu$.
\end{theorem}

\begin{proof}
For $k\ge2$ let $T_k=C_{k+1,k}$ over $\F_2$: it is reversible, lies in $\Sy_{k+1}$ and not in $\Sy_k$ (Theorem~\ref{thm:Ckm}). Let $R\subseteq\prod_{k\ge2}T_k$ be the subring of \emph{eventually scalar} sequences: those $(r_k)$ for which there are $N$ and $\lambda\in\F_2$ with $r_k=\lambda$ for all $k>N$. It contains $1$ and is reversible, since the condition is componentwise.

$R\in\Spu$: let $a=(a_k)$ with $a_k=\lambda$ for $k>N$, and let $L=\operatorname{lcm}(3,4,\dots,N+1)$ if $N\ge2$, $L=1$ otherwise. Suppose $a^Lbc=0$. If $2\le k\le N$, since $k+1\mid L$, $T_k$ lies in $\Sy_L$ (Proposition~\ref{prop:basica}) and $a_k^Lc_kb_k=0$. If $k>N$, $a_k=\lambda$ is central; if $\lambda=0$ there is nothing to prove, and if $\lambda=1$ the hypothesis is $b_kc_k=0$, hence $c_kb_k=0$. Thus $a^Lcb=0$, with $L$ depending only on $a$.

$R\notin\Sy_k$ for any $k$: if $d,b,c\in T_k$ satisfy $d^kbc=0\neq d^kcb$, the sequences equal to $d,b,c$ in component $k$ and $0$ elsewhere lie in $R$ and are witnesses. Since $\Sy_1\subseteq\Sy_2$, also $R\notin\Sy_1$.
\end{proof}

\begin{theorem}\label{thm:CnoA}
Let $R=\prod_{k\ge2}B_k$ be the full product of the rings of Definition~\ref{def:Bk}, all over the same field $K$, with $g=g_k$ satisfying the conditions of Definition~\ref{def:Bk} for each $k$. Then $R$ satisfies $abc=0\Rightarrow a^2cb=0$ for all $a,b,c$, so $R\in\Spi$, and $R\notin\Spu$. In particular $\Spu\subsetneq\Spi$.
\end{theorem}

\begin{proof}
Recall that $B_k$ is graded and local, with radical $J$ the augmentation ideal, free in degrees $\le k+1$ and zero in degrees $\ge k+3$.

$R$ satisfies $abc=0\Rightarrow a^2cb=0$: it suffices to check it in each $B_k$. Let $a,b,c\in B_k$ be nonzero with $abc=0$. If $a\notin J$, $a$ is a unit, so $bc=0$, $cb=0$ by reversibility, and $a^2cb=0$. If $a\in J$, let $\hat a,\hat b,\hat c$ be their nonzero homogeneous components of lowest degree, of degrees $d\ge1$, $\beta,\gamma\ge0$. The component of degree $d+\beta+\gamma$ of $abc$ is the image of $\hat a\hat b\hat c$. If $d+\beta+\gamma\le k+1$, this image is the product in the free algebra, which has no zero divisors, and $abc\neq0$: a contradiction. Hence $d+\beta+\gamma\ge k+2$, and every component of $a^2cb$ has degree $\ge2d+\beta+\gamma\ge k+3$, so $a^2cb=0$.

$R\notin\Spu$: let $a=(x,x,x,\dots)$. For each exponent $k\ge2$, the elements $b,c$ equal to $y$ and $x-y$ in component $k$ and $0$ elsewhere satisfy $a^kbc=0$ and $a^kcb\neq0$ (proof of Theorem~\ref{thm:Bk}). For the exponent $1$ we use the component $B_2$: with $b=xy$ and $c=x-y$ in this component and $0$ elsewhere, and in the notation of Definition~\ref{def:Bk} ($n=4$),
\[
\begin{aligned}abc&=x\cdot xy\cdot(x-y)=xxyx-xxyy=e_1-f_0\mapsto t-t=0,\\ acb&=x(x-y)xy=xxxy-xyxy=e_0\mapsto1\neq0,\end{aligned}
\]
since $xyxy$ lies in neither orbit. No exponent works for $a$.
\end{proof}

\begin{proposition}\label{cor:Crev}
$\Spi\subsetneq$ reversible.
\end{proposition}

\begin{proof}
Let $Y$ be the set of words in $x,b,c$ whose cyclic word contains an $x$, a $b$ and a $c$ in this cyclic order, not necessarily consecutive. It is closed under rotation, since the condition only depends on the cyclic word, and under superwords, since inserting letters does not change the cyclic order of three positions. By Corollary~\ref{cor:monorev}, $A=K\langle x,b,c\rangle/(Y)$ is reversible. Moreover $xbc=0$, but $x^ncb\neq0$ for every $n\ge1$: in the cyclic word $x^ncb$, read from any $x$, the $c$ comes before the $b$. Hence $A\notin\Spi$.
\end{proof}

As Proposition~\ref{prop:finitoNU} requires, $A$ is infinite and $x$ is neither nilpotent nor a unit.

\begin{theorem}[The full chain]\label{thm:cadena}
For every $k\ge2$,
\[
\Sy_1\subsetneq\Sinf\subsetneq\Sy_k\subsetneq\textstyle\bigcup_j\Sy_j\subsetneq\Spu\subsetneq\Spi\subsetneq\text{reversible}.
\]
For finite rings, on the other hand, $\bigcup_j\Sy_j=\Spu=\Spi=$ reversible.
\end{theorem}

\begin{proof}
The inclusions are Proposition~\ref{prop:cadenaNU}, and the finite case is Proposition~\ref{prop:finitoNU}. The following table gives, for each inequality, a ring lying in the larger class and not in the smaller one.
\begin{center}
\small
\begin{tabular}{lll}
\toprule
strict inclusion & separating example & reference\\
\midrule
$\Sy_1\neq\Sinf$ & $\F_2Q_8$ & Prop.~\ref{prop:Q8}\\
$\Sinf\neq\Sy_k$ & $C_{k,p}$, $p$ prime, $p\neq k$ & Thm.~\ref{thm:Ckm}\\
$\Sy_k\neq\bigcup_j\Sy_j$ & $C_{k+1,k}$ & Thm.~\ref{thm:Ckm}\\
$\bigcup_j\Sy_j\neq\Spu$ & $\prod C_{k+1,k}$, eventually scalar & Thm.~\ref{thm:unionA}\\
$\Spu\neq\Spi$ & $\prod_{k\ge2}B_k$ & Thm.~\ref{thm:CnoA}\\
$\Spi\neq$ reversible & $K\langle x,b,c\rangle/(Y)$ & Prop.~\ref{cor:Crev}\\
\bottomrule
\end{tabular}
\end{center}
\end{proof}

\section{Bounds for the smallest order}\label{sec:cotas}

We consider the smallest order of a reversible ring not in $\Sy_k$; for the case of reversible nonsymmetric rings, see~\cite{Szabo,MS}. We first give a lower bound of the form $2^{\max(8,k+4)}$. Over $\F_2$, the family $B_k$ of Section~\ref{sec:B} gives the upper bound $2^{2^{k+2}-1+\deg g}$, which for $k\ge4$ we improve to $2^{k^2+7k+9}$ in Theorem~\ref{thm:Mk}.

\begin{proposition}[Reduction to the local case]\label{prop:local}
If there is a finite reversible ring not in $\Sy_k$, there is a local one, of order at most $|R|$.
\end{proposition}

\begin{proof}
A finite reversible ring is abelian, hence a product of local rings, and a product lies in $\Sy_k$ if and only if each factor does.
\end{proof}

\begin{lemma}\label{lem:d1}
Let $R$ be a finite local ring with $R/J\cong\F_p$ and $\dim_{\F_p}J/J^2\le1$. Then $R$ is commutative.
\end{lemma}

\begin{proof}
Since $R/J\cong\F_p$ is generated by the image of $1$, we have $R=\Z\cdot1+J$. If $J=J^2$, then by nilpotency $J=0$ and $R=\Z\cdot1$. Otherwise let $t\in J$ be such that its class generates $J/J^2$; then $J=\Z t+J^2\subseteq Rt+J^2$. Since $J\cdot R=J$, we get $J^2=J(Rt+J^2)\subseteq Jt+J^3\subseteq Rt+J^3$, and by induction $J\subseteq Rt+J^n$ for every $n$; by nilpotency, $J=Rt$. Then $R=\Z\cdot1+Rt=\Z\cdot1+(\Z\cdot1+Rt)t=\Z\cdot1+\Z t+Rt^2$, and by induction $R=\sum_{i<n}\Z t^i+Rt^n$ for every $n$. Since $t^n\in J^n=0$ for large $n$, $R=\Z[t]$ is commutative.
\end{proof}

\begin{proposition}[Lower bound]\label{prop:cotainf}
If $R$ is finite, reversible and not in $\Sy_k$, then $|R|\ge2^{\max(8,k+4)}$.
\end{proposition}

\begin{proof}
The bound $2^8$ is that of~\cite{Szabo}, since $R$ is not symmetric. For the other one, by Proposition~\ref{prop:local} we may assume $R$ local, with residue field $\F_q$. Let $a,b,c$ satisfy $a^kbc=0$ and $a^kcb\neq0$. None of $a,b,c$ is a unit, since otherwise the conclusion would follow from reversibility (Remark~\ref{obs:colapso} and Proposition~\ref{prop:posicion}). Hence $a^kcb\in J^{k+2}$, and $J^{k+2}\neq0$. Since $J$ is nilpotent ($J^i=J^{i+1}$ would give $J^i=0$), the layers $J^i/J^{i+1}$ are nonzero for $0\le i\le k+2$, and each has at least $q$ elements. If $q=p$ is prime, since $R$ is not symmetric it is not commutative, so by Lemma~\ref{lem:d1} $|J/J^2|\ge p^2$, whence $|R|\ge p^{k+4}\ge2^{k+4}$. If $q\ge4$, then $|R|\ge q^{k+3}\ge2^{2k+6}$.
\end{proof}

Over $\F_2$, the order of $B_k$ (Definition~\ref{def:Bk}) is minimized by taking $g$ of minimal degree. If $n$ is even, $g=(t+1)^2$, of degree $2$; for $k=2$ this is the ring $B$ of Section~\ref{sec:B}. If $n$ is odd, $t^n-1$ has no repeated factors and $g$ is an irreducible factor other than $t+1$, of degree $\min\{\operatorname{ord}_d(2): d\mid n,\ d>1\}$.
\begin{center}
\begin{tabular}{ccc}
\toprule
$k$ & $n$ & $\dim_{\F_2}B_k$\\
\midrule
2 & 4 & $15+2=17$\\
3 & 5 & $31+4=35$\\
4 & 6 & $63+2=65$\\
5 & 7 & $127+3=130$\\
\bottomrule
\end{tabular}
\end{center}
For the family $B_k$, other fields do not improve the order. Over $\F_2$ we can take $\deg g\le n-1=k+1$ (for instance $g=(t^n-1)/(t-1)$), so $|B_k|\le2^{2^{k+2}+k}$. Over $\F_q$ with $q\ge3$ we have $\deg g\ge1$, hence $|B_k|\ge q^{2^{k+2}}\ge3^{2^{k+2}}$, and $3^{2^{k+2}}>2^{2^{k+2}+k}$ because $(\log_23-1)\,2^{k+2}>0.58\cdot2^{k+2}>k$.

The size of $B_k$ is due to Lemma~\ref{lem:rot}, which requires the algebra to be free below degree $n$: $2^{k+2}-1$ dimensions for that alone. Corollary~\ref{cor:monorev} allows monomial relations in low degrees.

\begin{theorem}\label{thm:Mk}
Let $k\ge1$, let $X^+$ be the set of nonempty words in $x,y$, and let $N_k\subseteq X^+$ be the set of words with at most $k+1$ letters $x$, at most two letters $y$ and, if they have two $y$'s, with these cyclically adjacent (that is, the word is a rotation of $x^iyy$). Let $Z_k=X^+\setminus N_k$ and $M_k=\F_2\langle x,y\rangle/(Z_k)$. Then $M_k$ is reversible, is not in $\Sy_k$, lies in $\Sy_m$ for every $m\ge k+2$, and $|M_k|=2^{k^2+7k+9}$.
\end{theorem}

\begin{proof}
The three conditions defining $N_k$ are preserved under taking nonempty factors and depend only on the cyclic word, so $N_k$ is closed under factors and rotations. Hence $Z_k$ is closed under superwords and rotations, and $M_k$ is reversible by Corollary~\ref{cor:monorev}; a basis of $M_k$ is formed by the empty word and the words in $N_k$. With $a=x$, $b=y$, $c=xy$: $a^kbc=x^kyxy=0$, because its two $y$'s are not cyclically adjacent, and $a^kcb=x^{k+1}yy\neq0$. The longest word in $N_k$ has length $k+3$, so $J^{k+4}=0$ and $M_k\in\Sy_m$ for $m\ge k+2$ by Lemma~\ref{lem:nilp}. As for the dimension, $N_k$ contains $k+1$ words without $y$, $\frac{(k+2)(k+3)}2$ words of the form $x^iyx^j$ with $i+j\le k+1$, and $1+\sum_{i=1}^{k+1}(i+2)$ words with two $y$'s: the word $yy$ and the $i+2$ rotations of $x^iyy$. Adding these up and including the identity gives $k^2+7k+9$.
\end{proof}

By Lemma~\ref{lem:nilp} and Theorem~\ref{thm:Bk}, $B_k$ lies in $\Sy_m\setminus\Sy_k$ for every $m\ge k+1$, in particular for every proper multiple $m$ of $k$; likewise $M_k\in\Sy_m\setminus\Sy_k$ for every $m\ge k+2$. For example $B\in\Sy_4\setminus\Sy_2$ and $B_3\in\Sy_9\setminus\Sy_3$: these examples of the strict inclusions $\Sy_k\subsetneq\Sy_m$ are much smaller than the rings $C_{m,k}$ of Section~\ref{sec:div}.

\begin{remark}[A computational example of order $2^{14}$]\label{obs:R14}
Let $R_{14}=\F_2\langle x,y\rangle/I$ with $I$ homogeneous, with no relations in degree $2$ and:
\begin{itemize}
\item in degree $3$, the relations $xxx+xyx+xyy+yxx+yyy$, $xxy+xyy+yxx+yxy$ and $xxy+xyx+xyy+yyx$, which span a subspace invariant under rotation;
\item in degree $4$, further relations (imposed, not consequences of those in degree $3$), which together with the consequences of the degree-$3$ relations leave a quotient of dimension $2$ with basis $p=xxyx$ and $p'=xxxy$, where
$p'=xxxy=xyxx=xxyy=yyxx=xyxy=yxyy=yyyx$, $p=xxyx=yxxx=xyyx=yxxy=yxyx=xyyy=yyxy$ and $xxxx=yyyy=0$;
\item everything of degree $\ge5$ equal to zero.
\end{itemize}
Its graded dimensions are $(1,2,4,5,2)$. With $a=x$, $b=x+y$, $c=y$ we have $a^2bc=xxxy+xxyy=p'+p'=0$ and $a^2cb=xxyx+xxyy=p+p'\neq0$, so $R_{14}\notin\Sy_2$; since $J^5=0$, $R_{14}\in\Sy_m$ for every $m\ge3$. We have verified the reversibility of $R_{14}$ by computer with the reproducible procedure of Appendix~\ref{ap:comp}; we do not know a conceptual proof, and Remark~\ref{obs:nomono} shows that rotation invariance of each component $I_d$ is not enough.
\end{remark}

The table summarizes the smallest examples of reversible rings outside $\Sy_k$ constructed in this paper, over $\F_2$, together with the type of justification.
\begin{center}
\begin{tabular}{cccl}
\toprule
$k$ & lower bound & smallest example constructed & justification\\
\midrule
2 & $2^8$ & $2^{14}$ ($R_{14}$) & reproducible computer verification\\
  &       & $2^{17}$ ($B$) & proof in the text\\
3 & $2^8$ & $2^{35}$ ($B_3$) & proof in the text\\
4 & $2^8$ & $2^{53}$ ($M_4$) & proof in the text\\
5 & $2^9$ & $2^{69}$ ($M_5$) & proof in the text\\
$k\ge6$ & $2^{k+4}$ & $2^{k^2+7k+9}$ ($M_k$) & proof in the text\\
\bottomrule
\end{tabular}
\end{center}
The lower bound comes from~\cite{Szabo} and Proposition~\ref{prop:cotainf}. For $k=2,3$ the family $M_k$ gives $2^{27}$ and $2^{39}$, worse than $B$ and $B_3$. Appendix~\ref{ap:comp} also describes the state of a computer search in order $2^8$ for $k=2$.

\section{Open problems}\label{sec:prob}

\begin{enumerate}
\item \emph{Intersections.} By Proposition~\ref{prop:inter}, $\Sy_k\cap\Sy_m$ strictly contains $\Sy_{\gcd(k,m)}$ when neither of $k,m$ divides the other. What is the structure of the lattice generated by the classes $\Sy_k$? In particular, $\Sinf=\bigcap_p\Sy_p$: does a finite intersection suffice? Is $\Sy_2\cap\Sy_3=\Sinf$?
\item \emph{Smallest order.} How does the smallest order of a reversible ring outside $\Sy_k$ grow with $k$? It lies between $2^{\max(8,k+4)}$ and $2^{k^2+7k+9}$ for $k\ge4$; for $k=2$, between $2^8$ and $2^{14}$ (the upper bound $2^{14}$ rests on a computer verification; with a proof in the text it is $2^{17}$), and for $k=3$, between $2^8$ and $2^{35}$. Is the exponent linear in $k$?
\item \emph{Rotation without monomials.} Rotation invariance of each homogeneous component $I_d$ does not suffice for reversibility (Remark~\ref{obs:nomono}), although it does if $I$ is monomial (Corollary~\ref{cor:monorev}) or has relations only in the top degree (Lemma~\ref{lem:rot}). Which condition combining monomial relations in low degrees with invariant linear relations in the top degree guarantees reversibility? An answer might yield a conceptual proof for $R_{14}$ and smaller examples.
\end{enumerate}
Two further, narrower questions: whether $\Sy_k$ is preserved under passing to $R[t]$ or $R[t]/(t^n)$ (for reversibility, not in general~\cite{KL}), and how $\Sy_k$ behaves without identity, where it is no longer contained in the reversible rings.

\appendix
\section{Computer verifications}\label{ap:comp}

\subsection*{The rings \texorpdfstring{$B$ and $R_{14}$}{B and R14}}
Both are graded quotients of $\F_2\langle x,y\rangle$ by a homogeneous ideal $I$, with everything of degree $>4$ equal to zero. The script \texttt{verify.py}, available as an ancillary file (\texttt{anc/verify.py}) of the arXiv version of this paper and using only the Python~3 standard library, does the following for each of them:
\begin{enumerate}
\item it builds each component $I_L$ as the subspace spanned by the relations given in degree $L$ and by the products of $I_{L-1}$ with a letter on either side, by Gaussian elimination over $\F_2$;
\item it takes as basis of the quotient the nonpivot words (\emph{normal words}) and checks the graded dimensions, $(1,2,4,8,2)$ for $B$ and $(1,2,4,5,2)$ for $R_{14}$;
\item it computes the multiplication table by reducing each product of normal words modulo $I$;
\item it checks associativity on all triples of basis elements;
\item it checks the witness showing that the ring is not in $\Sy_2$;
\item it checks reversibility: for each $u\in J$ it compares the ranks of the maps $v\mapsto uv$ and $v\mapsto(uv,vu)$; they are equal if and only if $\ker(v\mapsto uv)\subseteq\ker(v\mapsto vu)$.
\end{enumerate}
It suffices to run over $u\in J$: the ring is $\F_2\oplus J$ with $J$ nilpotent, so every element outside $J$ is a unit, and if $u$ is a unit, $uv=0$ implies $v=0$. The $2^{16}$ (for $B$) and $2^{13}$ (for $R_{14}$) elements of $J$ are traversed in Gray-code order, updating the multiplication matrices by one basis element at each step. As a control, the same procedure detects that the algebra of Remark~\ref{obs:nomono} is not reversible. The output is:
\begin{verbatim}
== B: dim = 17, graded dimensions = [1, 2, 4, 8, 2]
   associative: True
   witness a^2=xx, b=y, c=x+y:  a^2bc = 0? True;  a^2cb != 0? True
   reversible (all u in J): True
== R14: dim = 14, graded dimensions = [1, 2, 4, 5, 2]
   associative: True
   witness a^2=xx, b=x+y, c=y:  a^2bc = 0? True;  a^2cb != 0? True
   reversible (all u in J): True
== Control (nonmonomial): dimensions = [1, 2, 4, 4, 2], reversible: False
\end{verbatim}
Over $\F_2$, $x-y=x+y$. The reversibility of $R_{14}$ was also confirmed by brute force over all $2^{28}$ pairs $(u,v)$, with independent code that builds the algebra and its multiplication table differently (available from the author on request).

\subsection*{Further checks of \texorpdfstring{$\Sy_2$}{S2}}
Membership in $\Sy_2$ was checked for further reversible nonsymmetric rings, some of them with squares that are neither central nor units, so that Lemma~\ref{lem:central} does not apply:
\begin{center}
\begin{tabular}{lll}
\toprule
Ring & Order & Check\\
\midrule
Example 4.1 of Szabo~\cite{Szabo} (with $J^4=0$) & $2^8$ & exhaustive\\
The 10 representatives of~\cite[Prop.~3.2]{Quat} over $\Z_4$ & $2^8$ & exhaustive\\
$\Z_9\langle x,y\rangle/(x^2-3,\,y^2-3,\,xy+yx)$~\cite{Quat,GMO} & $3^8$ & exhaustive\\
\bottomrule
\end{tabular}
\end{center}
None of them shows a failure of symmetry with a square as first entry. Example 4.1 of Szabo has $J^4=0$ and lies in $\Sy_2$ by Lemma~\ref{lem:nilp}; the check is only a control.

\subsection*{Search in order \texorpdfstring{$2^8$}{256} for \texorpdfstring{$k=2$}{k=2}}
By Proposition~\ref{prop:cotainf}, a reversible ring outside $\Sy_2$ has order at least $2^8$. We describe the state of a search for such a ring of order exactly $2^8$. It is not used in any proof; its code is not part of the ancillary files and has not been verified independently, so the figures below are only a record of the state of the problem.

\emph{Universe.} By Proposition~\ref{prop:local} it suffices to consider local rings $R$ of order $2^8$. By the proof of Proposition~\ref{prop:cotainf}, $R$ needs $J^4\neq0$, that is, five nonzero layers $J^i/J^{i+1}$ ($0\le i\le4$); if the residue field has $q$ elements, $q^5\le2^8$ forces $q=2$. Moreover $\dim J/J^2\ge2$ by Lemma~\ref{lem:d1}, and $\dim J^2/J^3\ge2$: the value $0$ would give $J^2=0$, and the value $1$ is excluded by~\cite[Prop.~3.2]{Szabo}, by which a reversible local ring with $\dim J^2/J^3=1$ and residue field $\F_2$ is commutative. Rings are classified by their type $(\dim J^i/J^{i+1})_i$.

Since $R/J=\F_2$, we have $2\in J$, hence $2^i\in J^i$, and the characteristic of $R$ divides $2^N$ if $J^N=0$. The associated graded ring $\operatorname{gr}R=\bigoplus J^i/J^{i+1}$ is a graded $\F_2$-algebra generated in degree $1$, whatever the characteristic of $R$. If $J^4=0$, then $R\in\Sy_2$ by Lemma~\ref{lem:nilp}; the nilpotency indices $5$ and $6$ remain, since seven or more nonzero layers, with $\dim J/J^2\ge2$ and $\dim J^2/J^3\ge2$, exceed order $2^8$.

\emph{Nilpotency index $5$.} If $J^5=0$, a failure of $\Sy_2$ is detected in $\operatorname{gr}R$, and the reversibility of $R$ imposes a necessary condition on $\operatorname{gr}R$. Indeed, if $a,b,c\in J$, the product $a^2bc$ lies in $J^4$ and depends only on the classes of $a,b,c$ in $J/J^2$, computed in $\operatorname{gr}R$; thus $R\notin\Sy_2$ if and only if there are $a_1,b_1,c_1\in\operatorname{gr}_1R$ with $a_1^2b_1c_1=0\neq a_1^2c_1b_1$ in $\operatorname{gr}_4R$. On the other hand, if $R$ is reversible, $\operatorname{gr}R$ satisfies the necessary condition $uv=0\Leftrightarrow vu=0$ for homogeneous $u\in\operatorname{gr}_iR$, $v\in\operatorname{gr}_{4-i}R$, because the product of two lifts lies in $J^4$ and coincides with the product in $\operatorname{gr}R$. It is therefore enough to enumerate the graded $\F_2$-algebras generated in degree $1$, of dimension $8$ and index $5$, that satisfy this condition. Since $1+d_1+d_2+d_3+d_4=8$ with $d_2\ge2$, we have $d_1\in\{2,3\}$. For $d_1=2$ the search produced $19$ graded algebras of index $5$ up to isomorphism, and $15$ of them satisfy the condition; for $d_1=3$, of type $(1,3,2,1,1)$, the degree-$2$ relations were enumerated up to the action of $GL_3(\F_2)$ together with all their extensions, and $22$ satisfy the condition. None of them fails $\Sy_2$. This rules out index $5$ in every characteristic.

\emph{Nilpotency index $6$.} The only possible type is $(1,2,2,1,1,1)$, and the characteristic divides $2^6$. Here the graded ring is not enough, and its filtered deformations must be considered. In characteristic $2$ the $672$ admissible deformations were enumerated: $192$ are reversible, and all of them are symmetric. In characteristics $4$ and $8$, $10$ of the $12$ parts into which the computation was split have been completed, with no reversible nonsymmetric rings. Characteristics $16$, $32$ and $64$ have not been examined.

Thus the case of order $2^8$ is reduced to type $(1,2,2,1,1,1)$ in characteristics $4$ to $64$; completing these cases and verifying the code independently would prove that the smallest reversible ring outside $\Sy_2$ has order greater than $2^8$.

\section*{Acknowledgements}
The author used the generative AI assistant Claude (Anthropic; model Claude Opus 5.5) during the preparation of this manuscript, to help draft and translate the text into English, to check proofs and examples, to write the verification script \texttt{verify.py}, and to carry out internal reviews of the manuscript. The reason for this use was to improve the English text, to obtain independent checks of the arguments and examples, and to make the computer verification reproducible. The author has reviewed and verified all the content and takes full responsibility for the originality, validity and integrity of the paper.

\end{document}